\documentclass[10pt,a4paper,twocolumn]{article}
\usepackage[T1]{fontenc}
\usepackage[utf8]{inputenc}
\usepackage{lmodern,microtype}
\usepackage{amsmath,amssymb,amsthm}
\usepackage{graphicx,xcolor}
\usepackage[a4paper,margin=19mm,columnsep=7mm]{geometry}
\usepackage[font=small,labelfont=bf]{caption}
\usepackage[hidelinks]{hyperref}
\graphicspath{{./}{figures/}} 

\newcommand{\C}{\mathbb C}
\newcommand{\Chat}{\widehat{\mathbb C}}
\newcommand{\R}{\mathbb R}
\newcommand{\bH}{\mathbb H}
\newcommand{\bS}{\mathbb S}
\newcommand{\cP}{\mathcal P}
\newcommand{\cC}{\mathcal C}
\newcommand{\G}{\Gamma}
\newcommand{\La}{\Lambda}
\newcommand{\PSL}{\operatorname{PSL}}
\newcommand{\rad}{\operatorname{rad}}
\newcommand{\area}{\operatorname{area}}

\newcommand{\sk}{\operatorname{sk}}
\newcommand{\PS}{\mathrm{PS}}

\newtheorem{theorem}{Theorem}
\newtheorem{conjecture}[theorem]{Conjecture}
\theoremstyle{definition}
\newtheorem*{question}{Question}

\newcommand{\magbox}[2]{\par\medskip\noindent
  \fcolorbox{teal!60!black}{teal!5}{\begin{minipage}{\dimexpr\columnwidth-2\fboxsep-2\fboxrule}
  \small\textbf{#1}\par\smallskip #2\end{minipage}}\par\medskip}

\title{\textbf{Four questions about circles}}
\author{Hee Oh}
\date{}

\begin{document}
\maketitle

\begin{abstract}
\noindent How many small circles are there in a circle packing? How can the
images of one circle accumulate? How many circles can a map send to circles
before it is forced to be a M\"obius transformation? And how many small tori
arise from the circles that it does send to circles? These questions can be
stated with pictures in the plane. Their answers come from dynamics on
hyperbolic manifolds of infinite volume, and from their higher-rank analogues.
\end{abstract}

\section{Circles in the kitchen and in the plane}

\begin{figure}[ht]
\centering
\includegraphics[width=.72\columnwidth,trim=156 0 61 0,clip]{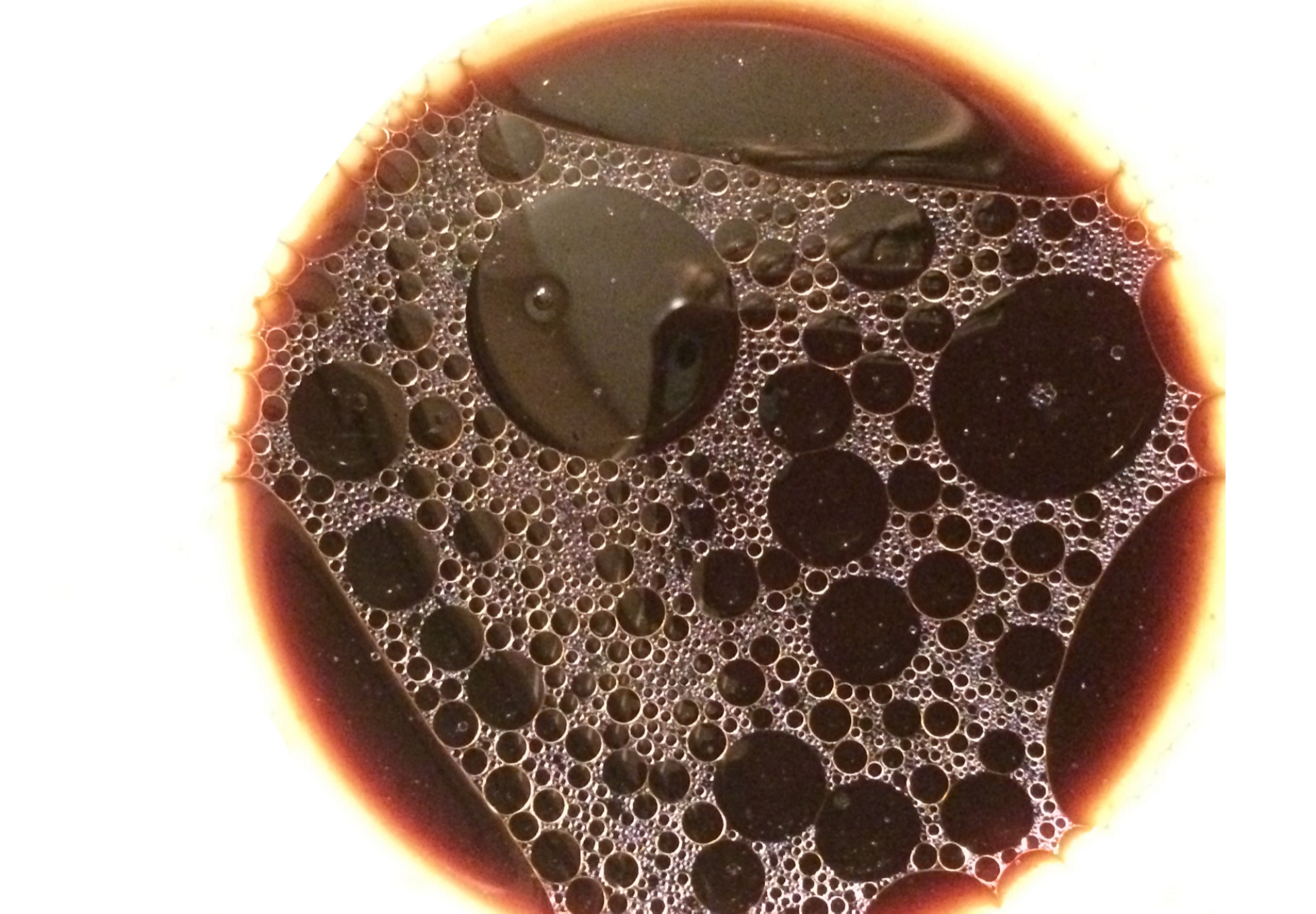}
\caption{When sesame oil meets soy sauce. Photo: Lori Sullivan.}
\label{fig:soy}
\end{figure}

Drop some sesame oil into soy sauce. The oil breaks up into many round
droplets, with smaller droplets filling the spaces between larger ones
(Figure~\ref{fig:soy}). The result looks very much like what I will call a
\emph{circle packing}: a configuration of countably infinitely many circles in
the plane. It is a beautiful physical phenomenon, but it is not yet a
mathematical construction. For that, we need a rule that tells us where to
place the next circle.

\begin{figure}[ht]
\centering
\includegraphics[width=.9\columnwidth]{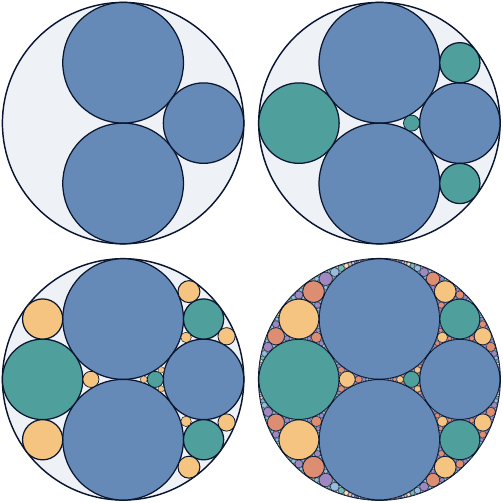}
\caption{Constructing an Apollonian circle packing: four mutually tangent circles (blue), the next two steps (green and yellow), and the packing drawn up to a small scale.}
\label{fig:apollonian}
\end{figure}

The oldest such rule goes back more than two thousand years, to Apollonius of
Perga. He proved that, given three mutually tangent circles in the plane, there
are exactly two circles tangent to all three. Begin with four mutually tangent
circles. Between them there are four curved triangular regions, and in each of
them Apollonius' theorem allows us to place exactly one new circle tangent to
the three sides. This creates new triangular regions, and we repeat. Continuing
indefinitely, we obtain an \emph{Apollonian circle packing}
(Figure~\ref{fig:apollonian}).

\begin{figure}[ht]
\centering
\includegraphics[width=.78\columnwidth]{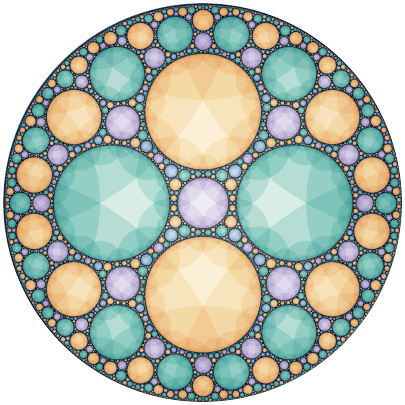}
\caption{A Sierpi\'nski-type circle packing. The shading of the disks shows the action of its symmetry group.}
\label{fig:carpet}
\end{figure}

Figure~\ref{fig:carpet} shows a very different example. Here the circles do not
touch each other. If we remove all the open disks, the remaining set is
homeomorphic to the well-known Sierpi\'nski carpet. There is no simple
Apollonius-type rule that generates this picture. So where does it come from?

It turns out that both packings come from the same source: the limit set of a
\emph{Kleinian group}. From this point of view, questions about circles become
questions about dynamics. I would like to explain how four such questions,
which can be asked in front of a picture, lead to dynamics and rigidity in
spaces that have many symmetries but infinite volume. A more complete and more
technical account can be found in my ICM article \cite{OhICM}.

\section{The symmetries behind the pictures}

The group $\PSL_2(\C)$ acts on the extended complex plane
$\Chat=\C\cup\{\infty\}$ by M\"obius transformations
\[
\begin{pmatrix}a&b\\c&d\end{pmatrix}z=\frac{az+b}{cz+d}.
\]
These maps send circles to circles, where a line is regarded as a circle through
$\infty$. A Kleinian group $\G$ is a discrete subgroup of $\PSL_2(\C)$, and its
\emph{limit set} $\La\subset\Chat$ is the set of accumulation points of an orbit
$\G z$, $z\in\Chat$. We always assume that $\G$ is non-elementary, that is,
that $\La$ is infinite; then $\La$ is the smallest non-empty closed set
invariant under $\G$.

For each of the packings $\cP$ in Figures~\ref{fig:apollonian}
and~\ref{fig:carpet}, there is a Kleinian group $\G$ such that
\[
\G\cP=\cP\qquad\text{and}\qquad\overline{\bigcup_{C\in\cP}C}=\La .
\]
The packing consists of only countably many circles, but the closure of their
union is much larger: it is what remains after we remove all the open disks.

For packings with such a symmetry group, we ask four questions.
\begin{enumerate}
\item[I.] \textbf{Circle counting.} How many circles in $\cP$ have radius at
least $t$, as $t\to0$?
\item[II.] \textbf{Orbit closures.} Pick a circle $C$. What is the closure of its
orbit $\G C$ in the space of all circles?
\item[III.] \textbf{Rigidity.} How many circles can a non-M\"obius
homeomorphism between two limit sets send to circles?
\item[IV.] \textbf{Torus counting.} If $C$ and $f(C)$ are both circles, their
product $C\times f(C)$ is a torus. How many such tori have area at least $t$, as
$t\to0$?
\end{enumerate}

\subsection*{One dimension up}

To see where dynamics enters, we move from the plane into hyperbolic
three-space. In the upper half-space model,
\[
\bH^3=\{(z,y):z\in\C,\ y>0\},\qquad
ds=\frac{\sqrt{|dz|^2+dy^2}}{y},
\]
and the boundary of $\bH^3$ is precisely $\Chat$. Geodesic planes are vertical
planes and hemispheres orthogonal to the boundary. Hence
\begin{center}
\emph{a circle in $\Chat$ is the same thing as a geodesic plane in $\bH^3$.}
\end{center}
A M\"obius transformation is a composition of inversions in circles, and an
inversion in a circle extends to $\bH^3$ as the inversion in the hemisphere
above it. In this way $\PSL_2(\C)$ becomes the group of
orientation-preserving isometries of $\bH^3$; this is Poincar\'e's extension
theorem. A Kleinian group therefore acts by isometries on $\bH^3$, and because it
is discrete, its orbits do not accumulate inside $\bH^3$.

\begin{figure}[ht]
\centering
\includegraphics[width=\columnwidth]{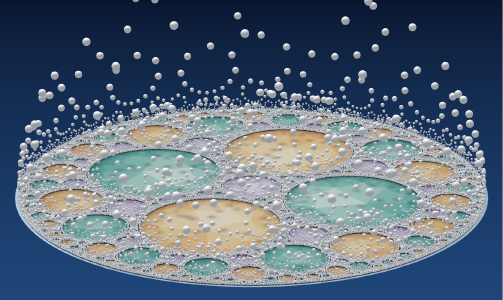}
\caption{Snow falling in hyperbolic space. An orbit $\G o$ accumulates only on the boundary, and where it accumulates is the limit set.}
\label{fig:snow}
\end{figure}

I like to think of an orbit $\G o$, $o\in\bH^3$, as snow falling in hyperbolic
space. The snow does not accumulate in the air. It accumulates only on the
ground, and the place where it accumulates is the limit set
(Figure~\ref{fig:snow}).

\begin{figure}[ht]
\centering
\includegraphics[width=.8\columnwidth,trim=470 128 216 227,clip]{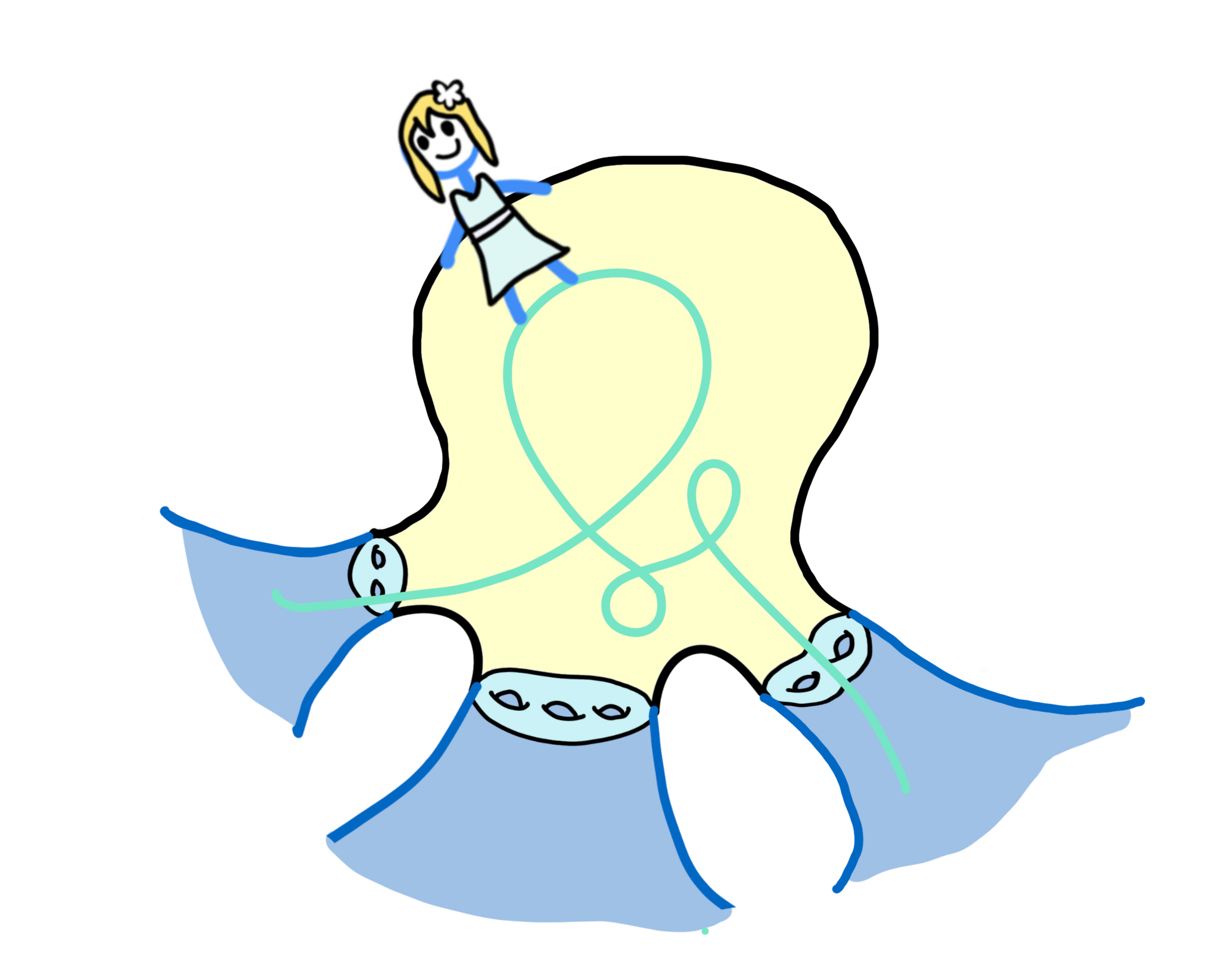}
\caption{A traveller in a hyperbolic manifold of infinite volume. The convex core is yellow; the blue ends are responsible for the infinite volume.}
\label{fig:manifold}
\end{figure}

Passing to a subgroup of finite index, we may assume that $\G$ is torsion-free.
Then the quotient $M=\G\backslash\bH^3$ is a complete hyperbolic $3$-manifold.
If $M$ has finite volume, $\G$ is called a \emph{lattice}, and in this case
$\La=\Chat$: there is no interesting picture to draw. The groups behind our
pictures have quotients of \emph{infinite} volume. They are nevertheless
well-behaved: they are \emph{geometrically finite}, which means that the
\emph{convex core} of $M$, the smallest closed convex subset carrying all the
topology of $M$, has finite volume (Figure~\ref{fig:manifold}).
Such groups are abundant. Up to
conjugation there are only countably many lattices, whereas geometrically finite
groups come in continuous families, and every finitely generated Kleinian group
is a limit of geometrically finite ones. This last statement is the density
conjecture of Bers, Sullivan and Thurston, now a theorem
\cite{NamaziSouto,Ohshika}.

\subsection*{Where the round holes come from}

\begin{figure}[ht]
\centering
\includegraphics[width=\columnwidth]{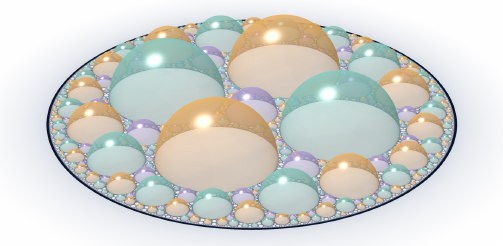}
\caption{Where the round holes come from: the boundary surfaces of the convex core lift to hemispheres, one above each hole of the carpet in Figure~\ref{fig:carpet}.}
\label{fig:domes}
\end{figure}

We can now say where the picture in Figure~\ref{fig:carpet} comes from (Figure~\ref{fig:domes}). Suppose that the
boundary of the convex core of $M$ consists of compact totally geodesic surfaces. In
$\bH^3$, these surfaces lift to infinitely many disjoint geodesic planes, that is, to
hemispheres standing on circles. Each hemisphere cuts off a half-space lying outside
the convex hull of $\La$, and this half-space meets the boundary $\Chat$ in a round open
disk containing no limit points. These disks are the holes, and what remains after we remove
all of them is $\La$. So the circles in the packing are the traces at infinity of the finitely
many boundary surfaces of the convex core, seen from the universal cover. The Apollonian
packing arises in the same way, except that there the boundary surfaces have cusps, and this is
why the disks touch.

\subsection*{What the limit set remembers}

Assume from now on that $\G$ is geometrically finite and not a lattice. Its
limit set is a fractal of Hausdorff dimension $\delta<2$. This number also
describes the growth of $\G$ inside hyperbolic space: by a theorem of Roblin
\cite{Roblin}, for some constant $c>0$,
\[
\#\{\gamma\in\G : d(o,\gamma o)\le T\}\sim c\,e^{\delta T}
\qquad(T\to\infty).
\]
So a quantity that we see on the ground, the dimension of the snow cover, tells
us how much snow there is in the air. This is part of the theory developed by
Patterson and Sullivan \cite{Patterson,Sullivan79,Sullivan84}. The same theory
provides a canonical measure on $\La$, the \emph{Patterson--Sullivan measure}.
Lebesgue measure does not see $\La$ at all, since $\La$ has area zero; the
Patterson--Sullivan measure records how the orbit $\G o$ piles up on the
boundary.

\section{Counting circles}

How many circles remain visible at scale $t$? Let $\cP$ be a circle packing
consisting of finitely many $\G$-orbits. We assume that it is
\emph{locally finite}, that is, only finitely many circles of radius at least $t$
meet a given bounded region, for each $t>0$. We also assume that $\cP$
contains no infinite bouquet of circles, that is, no infinite family of circles
all tangent to one another at a common point. Both packings above satisfy these
assumptions.

\begin{theorem}[Kontorovich--Oh \cite{KO}, Oh--Shah \cite{OS}]
\label{thm:count}
If $\cP$ is bounded, then
\[
\#\{C\in\cP:\rad(C)\ge t\}\sim c_\cP\,t^{-\delta}\qquad(t\to0),
\]
where $\delta=\dim_{\mathrm H}\La$ and $c_\cP>0$ is a constant.
\end{theorem}

The Apollonian case was proved with Alex Kontorovich and the general case with
Nimish Shah. In the Apollonian case, $\delta=1.30568\ldots$
\cite{McMullenDim} is the same for all packings, because any two Apollonian
packings are related by a M\"obius transformation.

\magbox{Counting in practice}{For the packing in Figure~\ref{fig:apollonian},
normalize the outer circle to have radius~$1$. The four initial circles then have
radii $1,\frac12,\frac12,\frac13$, and Descartes' formula
$(a+b+c+d)^2=2(a^2+b^2+c^2+d^2)$ for the curvatures of four mutually tangent
circles, with the outer curvature taken to be $-1$, determines all the others.
A computer count gives the following numbers $N(t)$ of circles of radius at
least $t$, the outer circle included.
\begin{center}
\begin{tabular}{@{}lrc@{}}
$t$ & $N(t)$ & $N(t)\,t^{\delta}$\\\hline
$10^{-1}$ & 9 & 0.445\\
$10^{-2}$ & 169 & 0.414\\
$10^{-3}$ & 3\,329 & 0.403\\
$10^{-4}$ & 67\,167 & 0.402\\
$10^{-5}$ & 1\,359\,171 & 0.403\\
$10^{-6}$ & 27\,463\,395 & 0.402
\end{tabular}
\end{center}
The last column settles near the constant $c_\cP$ of Theorem~\ref{thm:count}.}

\begin{figure}[ht]
\centering
\includegraphics[width=.72\columnwidth,trim=29 11 34 23,clip]{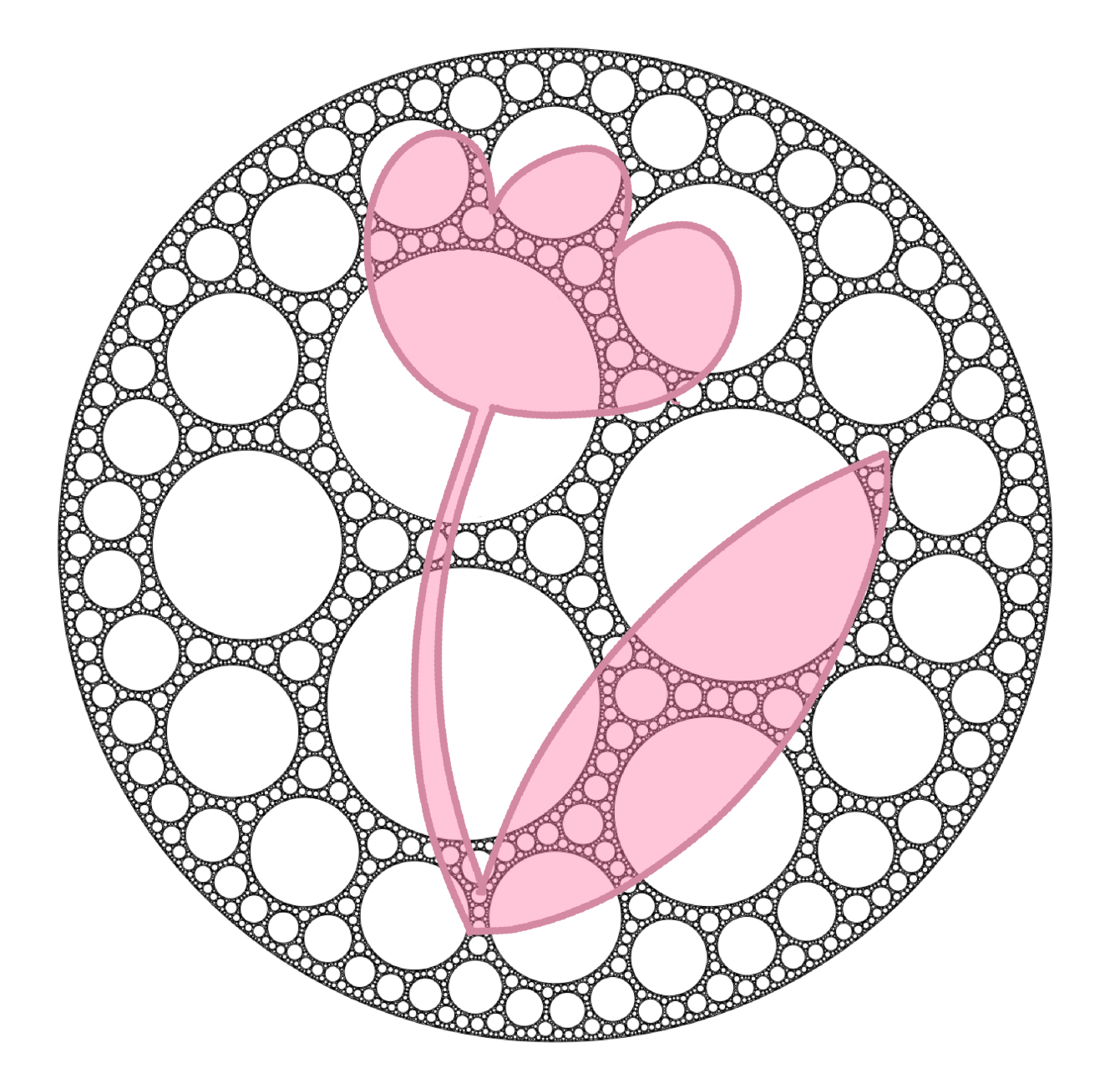}
\caption{How many small circles lie in the flower?}
\label{fig:flower}
\end{figure}

We can also count inside a region. If $\mathcal R\subset\C$ is bounded by a
piecewise algebraic curve, such as the flower in Figure~\ref{fig:flower}, then
\[
\#\{C\in\cP:\rad(C)\ge t,\ C\subset\mathcal R\}
\sim c_\cP\,\nu_{\PS}(\mathcal R\cap\La)\,t^{-\delta},
\]
where $\nu_{\PS}$ is the Patterson--Sullivan measure, suitably normalized
\cite{OS}. In other words, small circles are distributed according to the
Patterson--Sullivan measure.

\subsection*{Why the exponent is $\delta$}

A circle of radius $r$ in $\C$ bounds a hemisphere whose highest point is at
height $r$. In the hyperbolic metric, the distance from height $1$ down to height
$r$ is $\log(1/r)$. So a circle of radius at least $t$ corresponds to a geodesic
plane that comes within distance about $\log(1/t)$ of a fixed part of $\bH^3$. If
the number of such planes grows like the number of orbit points, we should find
about $e^{\delta\log(1/t)}=t^{-\delta}$ of them.

\begin{figure}[ht]
\centering
\includegraphics[width=\columnwidth,trim=8 24 7 31,clip]{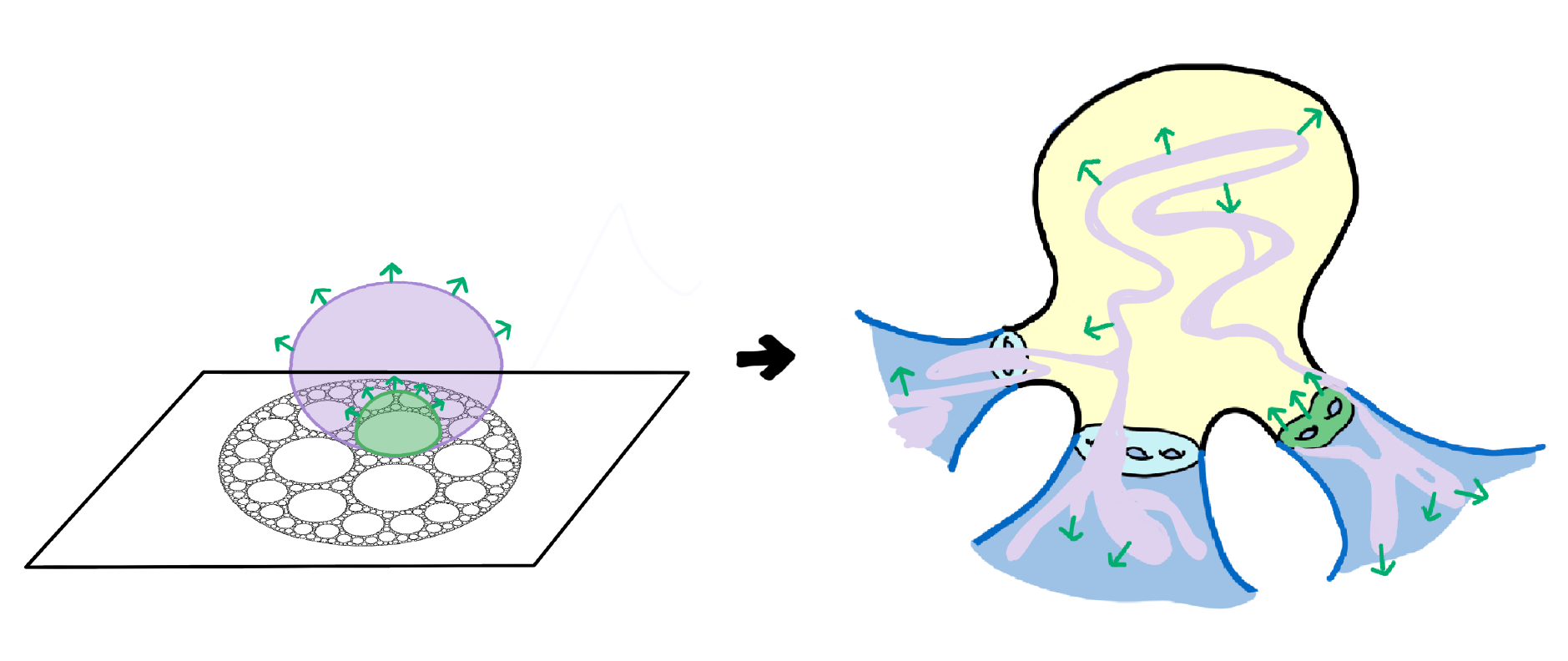}
\caption{Orthogonal translates of a geodesic surface, in $\bH^3$ (left) and in the quotient manifold (right). As $t\to\infty$, most of the translate escapes into the ends.}
\label{fig:translates}
\end{figure}

This explains the exponent, but not why there is a true asymptotic, nor where the
constant comes from. For this we go to the quotient $M$. The hemisphere above a
circle $C\in\cP$ descends to a closed immersed geodesic surface $S$ in $M$. Take
all unit normal vectors to $S$, and let them flow for time $t$ under the geodesic
flow $g^t$ on the unit tangent bundle $T^1M$. We obtain the \emph{orthogonal
translates} of $S$ at distance $t$. Upstairs, they look like expanding balloons
(Figure~\ref{fig:translates}). Counting circles amounts to understanding how these
balloons spread out in $M$.

If $M$ had finite volume, they would become equidistributed in $T^1M$. In
infinite volume, most of the translate escapes to infinity, and the part that
remains in a fixed compact set has mass tending to zero. But it tends to zero at a
precise rate. Writing $N_S$ for the unit normal bundle of $S$, with its
Riemannian volume, we have
\[
e^{(2-\delta)t}\,(g^t)_*\mathrm{vol}_{N_S}\ \Longrightarrow\
\sk(S)\cdot m^{\mathrm{BR}}\qquad(t\to\infty).
\]
After we magnify by the factor $e^{(2-\delta)t}$, a limit appears. It is an
\emph{infinite} measure $m^{\mathrm{BR}}$, called the Burger--Roblin measure
\cite{Burger,Roblin}, which is built out of the Patterson--Sullivan measure (we
have absorbed a normalizing constant in it). The coefficient $\sk(S)$ is a
geometric invariant of the surface, its \emph{skinning size}; it is what
becomes the constant $c_\cP$ in the counting theorem. The assumption on bouquets
is there to ensure that it is finite.

\section{Orbit closures of circles}

Pick a circle $C$ that meets the limit set, and consider all its translates
$\gamma C$, $\gamma\in\G$. They all lie in the space
\[
\cC_\La=\{C: C\cap\La\ne\emptyset\}.
\]
Is the orbit $\G C$ closed, dense in $\cC_\La$, or something in between?

\begin{figure}[ht]
\centering
\includegraphics[width=\columnwidth]{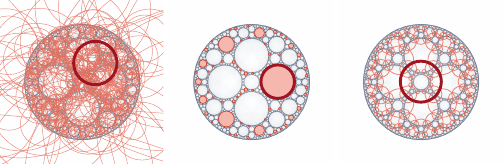}
\caption{Three orbits of a red circle; some of its translates are drawn in pink. Left: an orbit that is expected to be dense; its circles also leave the disk that contains the limit set. Middle: a closed orbit that we can see, since the red circle belongs to the packing. Right: a closed orbit that is not at all obvious from the picture.}
\label{fig:orbits}
\end{figure}

In general one cannot expect a simple answer. Suppose that $\G$ preserves a round
disk, so that $\La$ is contained in a circle, and that $\La$ is this whole
circle. Then $\G$ is the group of a hyperbolic surface. A circle $C$
perpendicular to $\La$ corresponds to a geodesic on this surface, and the closure
of $\G C$ is as complicated as the closure of that geodesic, which can be a
fractal set. The answer therefore depends on the shape of the limit set.

We call $\La$ a \emph{round Sierpi\'nski carpet} if
\[
\Chat\smallsetminus\La=\bigcup_{i=1}^\infty B_i,
\]
where the $B_i$ are round open disks with mutually disjoint closures, as in
Figure~\ref{fig:carpet}. We say that a circle $C$ \emph{separates} $\La$ if both
components of $\Chat\smallsetminus C$ contain points of $\La$.

\begin{theorem}[McMullen--Mohammadi--Oh \cite{MMO1}, Benoist--Oh \cite{BO}]
\label{thm:orbit}
Let $\La$ be a round Sierpi\'nski carpet. For every circle $C$ separating $\La$,
the orbit $\G C$ is either closed or dense in $\cC_\La$.
\end{theorem}

The first of these papers treats the case without cusps, and the second treats
geometrically finite groups in general. A circle that does not separate $\La$ can
show a third type of behaviour, but such circles are easy to analyze.

\begin{figure}[ht]
\centering
\includegraphics[width=.75\columnwidth]{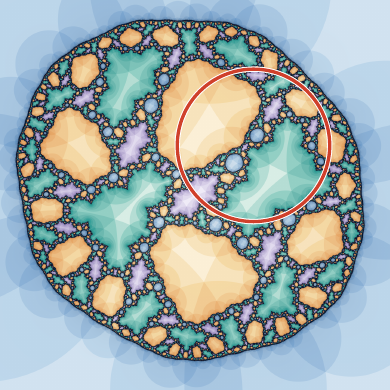}
\caption{A general Sierpi\'nski carpet, obtained by deforming the one in Figure~\ref{fig:carpet}, and a separating circle. The complementary disks are no longer round.}
\label{fig:generalcarpet}
\end{figure}

What happens if we bend the picture? As we saw, the round holes come from totally
geodesic boundary surfaces of the convex core of $M$. We may deform the hyperbolic structures on these surfaces, and each
deformation gives a new hyperbolic $3$-manifold. In the limit set, the
complementary round disks turn into Jordan disks, bounded by curves that are
in general not circles (Figure~\ref{fig:generalcarpet}). A closed-or-dense
dichotomy still holds, but now in the space $\cC_\La^*$ of circles separating
$\La$ \cite{MMO2,BO}: \emph{for $C\in\cC_\La^*$, the orbit $\G C$ is either closed
or dense in $\cC_\La^*$.} The change of space is necessary. Yongquan Zhang found an
orbit that is closed in $\cC_\La^*$ but not in $\cC_\La$ \cite{Zhang}.

\subsection*{A traveller who rarely comes home}

What does this have to do with dynamics? The space of oriented circles is the
homogeneous space $\PSL_2(\C)/\PSL_2(\R)$, since the stabilizer of the oriented
real line is $\PSL_2(\R)$. Understanding the closure of $\G C$ is therefore
the same as understanding the closure of an orbit of $\PSL_2(\R)$ on
$\G\backslash\PSL_2(\C)$. The group $\PSL_2(\R)$ contains the unipotent subgroup
\[
U=\left\{\begin{pmatrix}1&s\\0&1\end{pmatrix}:s\in\R\right\},
\]
and in finite volume, Ratner's celebrated theorem \cite{Ratner} describes all
orbit closures of such subgroups. In particular, in a finite-volume hyperbolic
$3$-manifold every geodesic plane is closed or dense, as was also shown by Shah
\cite{Shah}.

In infinite volume the main difficulty is lack of recurrence. To find an
accumulation point of a trajectory, we need the trajectory to come back. Imagine a
traveller moving along a unipotent trajectory in the manifold of
Figure~\ref{fig:manifold}. She may come back to the convex core from time to time,
but she spends most of her time far out in the ends; the proportion of time spent
in any given compact set tends to zero. The usual arguments, which rely on
trajectories spending most of their time in a compact set, are not available.

For Sierpi\'nski carpets, the geometry of circles comes to the rescue. A
separating circle $C$ meets $\La$ in a set containing a Cantor set that is
\emph{uniformly thick}: the gaps are never too long compared with their
distance from a given point of the set. The points of $C\cap\La$ are
related to the return times of the traveller. As a result, there is a constant
$\kappa>1$ such that for every $s>0$ she is back at some time between $s$ and
$\kappa s$, forward or backward. She is home for only a small proportion
of the time, but she returns at every scale. This turns out to be enough.

\subsection*{Higher dimensions}

\begin{figure}[ht]
\centering
\includegraphics[width=.68\columnwidth]{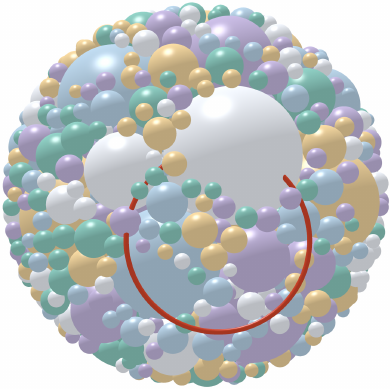}
\caption{A higher-dimensional round Sierpi\'nski carpet (schematic): the complement of infinitely many round balls. What is the closure of the orbit of the red circle?}
\label{fig:highdim}
\end{figure}

The same question makes sense for circles in the $d$-dimensional sphere
$\bS^d=\partial\bH^{d+1}$ and discrete groups of isometries of $\bH^{d+1}$. There
are round Sierpi\'nski carpets here as well: $\La$ is the complement in $\bS^d$ of
infinitely many round open balls with disjoint closures
(Figure~\ref{fig:highdim}). But there is a new possibility. Between a circle and
the whole sphere there are now intermediate subspheres
$C\subsetneq\Sigma\subsetneq\bS^d$. If $\Sigma$ has a closed orbit, then the
closure of $\G C$ is trapped inside the orbit of $\Sigma$. With Minju Lee, we
showed that this is the only thing that can happen.

\begin{theorem}[Lee--Oh \cite{LO}]
Let $\La\subset\bS^d$ be a round Sierpi\'nski carpet, and suppose that
$\G\backslash\bH^{d+1}$ has no cusps. For any circle $C$ meeting $\La$ in at least
two points, there is a subsphere $\Sigma\supseteq C$ such that $\G\Sigma$ is
closed and
\[
\overline{\G C}=\{D\in\cC_\La : D\subset\gamma\Sigma
\text{ for some }\gamma\in\G\}.
\]
\end{theorem}

If $\Sigma=C$, the orbit is closed; if $\Sigma=\bS^d$, it is dense. For the proof,
thick recurrence alone is not enough: the traveller might return only to places
very close to one of the infinitely many intermediate closed orbits. We had to show
that, unless she is trapped in one of them from the beginning, she also returns at
times when she is away from all of them in a controlled way. These intermediate
orbits form a kind of wild forest, and we were lost in it for a long time before
we found our way out.

\subsection*{Back to Apollonius}

It may come as a surprise that we do not know the answer for the oldest example.

\begin{conjecture}\label{conj}
Let $\La$ be the closure of an Apollonian circle packing. If $C$ separates $\La$,
then $\G C$ is either closed or dense in $\cC_\La$.
\end{conjecture}

\begin{figure}[ht]
\centering
\includegraphics[width=.72\columnwidth]{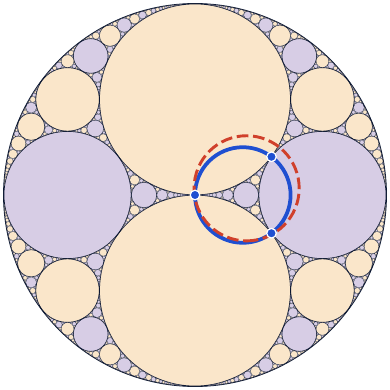}
\caption{The blue circle meets the Apollonian gasket in exactly three points, and its orbit is closed. What about the dashed red circle nearby?}
\label{fig:gasket}
\end{figure}

The method described above fails because circular slices can be very thin. Take
three mutually tangent circles in the packing. The circle through their three
points of tangency is orthogonal to all three, so it runs inside the three disks
and meets $\La$ in \emph{only three points} (Figure~\ref{fig:gasket}). Its orbit is
closed. A typical nearby circle is expected to have a dense orbit, but it, too, may meet
$\La$ in an extremely small set, and there are then too few returns to work with.
Since the Apollonian gasket is one of the most canonical of all circle packings, I
find this conjecture especially compelling.

\section{Maps that send circles to circles}

\begin{figure}[ht]
\centering
\includegraphics[width=\columnwidth]{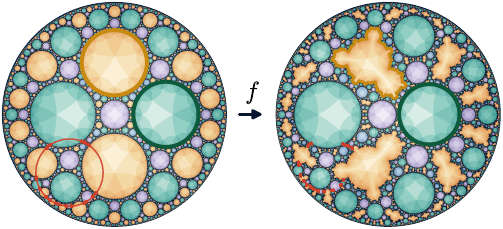}
\caption{A boundary map $f$. The green circle is sent to a circle and the yellow one is not. The red points on the left form the slice of the limit set by a circle; the red points on the right are their images.}
\label{fig:boundary}
\end{figure}

The first two questions concern one limit set. The next two concern a pair. Let
$\rho:\G\to\PSL_2(\C)$ be a discrete faithful representation. Under standard
hypotheses, there is a unique continuous embedding
\[
f:\La\to\Chat,\qquad f(\gamma\xi)=\rho(\gamma)f(\xi),
\]
called the \emph{boundary map} of $\rho$. In terms of snow, $f$ sends the place
where a sequence $\gamma_n o$ lands to the place where $\rho(\gamma_n)o$ lands.
Figure~\ref{fig:boundary} shows an example.

There is an obvious way to produce such a representation: conjugate $\G$ by a
M\"obius transformation $g$. Then $f$ is simply the restriction of $g$ to $\La$. If
$\G$ is a lattice, the Mostow--Prasad rigidity theorem says that there are no other
examples. (Here a M\"obius transformation is allowed to reverse orientation.) For
geometrically finite groups there are usually many others, and we
would like to know:

\begin{question}
How can we tell from $f$ that $\rho$ is a conjugation by a M\"obius
transformation?
\end{question}

If $f$ is M\"obius, then it sends every \emph{circular slice} $C\cap\La$ into a
circle. Is the converse true? Note that this is a condition on $f$ only on the
limit set. A slice $C\cap\La$ is typically a Cantor-like set, and we ask only that
its image be contained in \emph{some} circle.

\begin{theorem}[Kim--Oh \cite{KimOh1}]\label{thm:rigid}
Suppose that $\Chat\smallsetminus\La$ is disconnected, and that neither $\La$ nor
$f(\La)$ is contained in a circle. If $f$ sends every circular slice of $\La$ into
a circle, then $f$ extends to a M\"obius transformation. In particular, $\rho$ is a
conjugation.
\end{theorem}

The theorem applies, for instance, when $\La$ is a Jordan curve or a Sierpi\'nski
carpet. It does not apply to a totally disconnected limit set, whose complement is
connected.

There is an equivalent formulation without circles. Four distinct points of
$\Chat$ lie on a circle if and only if their cross-ratio
\[
[z_1,z_2,z_3,z_4]=\frac{(z_3-z_1)(z_4-z_2)}{(z_3-z_2)(z_4-z_1)}
\]
is real. A map that preserves \emph{all} cross-ratios is M\"obius; this is
elementary. Theorem~\ref{thm:rigid} says that, for boundary maps, it is enough to
preserve the \emph{reality} of cross-ratios.

In fact, we do not need all the slices. Dongryul Kim and I proved that if $f$ is not
M\"obius, then the union
\[
\mathcal E_f=\bigcup\{C\cap\La: f(C\cap\La)\text{ is contained in a circle}\}
\]
is very small. It has empty interior in $\La$ \cite{KimOh1} and, when $\G$ and
$\rho(\G)$ are geometrically finite and $\rho$ preserves parabolic elements, it has
zero Patterson--Sullivan measure \cite{KimOh2}. A single open set of good slices, or
a set of good slices of positive measure, already forces $f$ to be M\"obius.

\subsection*{Joining two manifolds}

The idea of the proof is to study $\G$ and $\rho(\G)$ \emph{together}. Put
\[
\G_\rho=\{(\gamma,\rho(\gamma)):\gamma\in\G\}
\subset\PSL_2(\C)\times\PSL_2(\C),
\]
a discrete group acting on $\bH^3\times\bH^3$, called the \emph{self-joining} of
$\G$ by $\rho$. An algebraic fact makes this useful: under the assumptions of
Theorem~\ref{thm:rigid}, $\rho$ is a conjugation by a M\"obius transformation, possibly
composed with complex conjugation, if and only if $\G_\rho$ is \emph{not} Zariski
dense in $\PSL_2(\C)\times\PSL_2(\C)$. Here a subgroup is called \emph{Zariski dense} if
it is not contained in any proper subgroup defined by polynomial equations in the real and
imaginary parts of the matrix entries. For example, if $\rho$ is the conjugation by $g$, then
$\G_\rho$ is contained in the proper subgroup $\{(h,ghg^{-1})\}$. So if $f$ is not M\"obius, then $\G_\rho$ is
Zariski dense, and this produces a lot of mixing.

Here is the rough idea of how mixing contradicts the hypothesis. Suppose that a slice
$C\cap\La$ is sent into a circle $C'$. The same is true of the pairs
$(\gamma C,\rho(\gamma)C')$ for all $\gamma\in\G$, by equivariance. The mixing
properties of diagonal flows on $\G_\rho\backslash(\PSL_2(\C)\times\PSL_2(\C))$
show that, for suitable $C$, these pairs accumulate on far too many pairs
$(D,D')$. In particular, there would be a slice $D\cap\La$ containing at least three
distinct points that is sent into two different circles $D'$ at once. This is absurd: since
$f$ is injective, the images of these three points are distinct, and three distinct points lie
on only one circle. The disconnectedness of
$\Chat\smallsetminus\La$ is used to make sure that slices do not disappear in the
limit.

The product $\bH^3\times\bH^3$ is a symmetric space of rank two. So a question
about circles in the plane has taken us to \emph{higher-rank} dynamics, still in
infinite volume.

\section{Counting tori}

\begin{figure}[ht]
\centering
\includegraphics[width=\columnwidth]{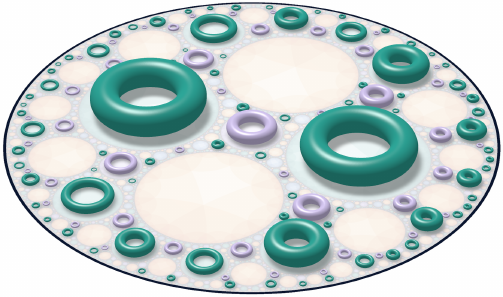}
\caption{A torus packing. Whenever $C$ and $f(C)$ are both circles, we draw a torus at the position of $C$; its two radii are proportional to those of $C$ and $f(C)$. Here $f$ is the map of Figure~\ref{fig:boundary}.}
\label{fig:tori}
\end{figure}

When $f$ is not M\"obius, a typical slice is not sent into a circle, but some
circles may be sent to circles, like the green one in Figure~\ref{fig:boundary}.
Whenever $C\subset\La$ is a circle and $f(C)$ is also a circle, their product is a
torus
\[
T=C\times f(C)\subset\Chat\times\Chat .
\]
If there is one such torus, there are infinitely many, since $\G_\rho$ permutes
them. In this way a pair of limit sets gives rise to a \emph{torus packing}
(Figure~\ref{fig:tori}).

For $T=C_1\times C_2$, let us define $\area(T)=\rad(C_1)\cdot\rad(C_2)$, ignoring
the factor $4\pi^2$. How many tori in the packing have area at least $a$?

\begin{theorem}[Edwards--Lee--Oh \cite{ELO2}]\label{thm:torus}
Suppose that $\G$ and $\rho(\G)$ are geometrically finite without cusps, that
neither limit set is contained in a circle, and that $\rho$ is not a conjugation. Let $\cP$ be a bounded, locally finite
torus packing consisting of finitely many $\G_\rho$-orbits, satisfying a mild
admissibility condition \textup{(}see \cite{ELO2}\textup{)}. Then
\[
\#\{T\in\cP:\area(T)\ge a\}\sim c_\cP\,a^{-\delta_\rho}\qquad(a\to0),
\]
where $c_\cP>0$ and $\delta_\rho>0$ depends only on $\rho$.
\end{theorem}

The exponent can be guessed as before. For a small circle $C$ in a bounded region, let
$\widehat C\subset\bH^3$ be the geodesic plane above it. Then $\rad(C)$ is comparable to
$e^{-d(o,\widehat C)}$. So the torus $\gamma C_1\times\rho(\gamma)C_2$ has area at least $a$
when the \emph{sum} of the distances from $o$ to the two planes above $\gamma C_1$ and
$\rho(\gamma)C_2$ is at most about $\log(1/a)$. Many elements $\gamma$ give the same torus,
because a circle has a large stabilizer. But if we choose among them one that moves $o$ as little as
possible, then these two distances are roughly $d(o,\gamma o)$ and $d(o,\rho(\gamma)o)$. This
suggests the correct exponent: $\delta_\rho$ is the exponential growth rate of
\[
\#\{\gamma\in\G: d(o,\gamma o)+d(o,\rho(\gamma)o)\le T\}.
\]

\subsection*{Local mixing}

The engine behind this theorem is \emph{local mixing}. On a space of finite volume,
the classical theorem of Howe and Moore says that a diagonal flow $a_t$ is mixing:
if $\mathcal O$ is a nice open set, its translate $\mathcal Oa_t$ spreads out evenly
over the whole space as $t\to\infty$. In infinite volume, the part of
$\mathcal Oa_t$ that remains in a compact set tends to zero, and local mixing asks
for its precise rate, and for the limit after we renormalize by this rate.

For a geometrically finite hyperbolic $3$-manifold the rate is $e^{-(2-\delta)t}$, as we saw for
translates of surfaces. For $\G_\rho$ the diagonal group is two-dimensional, so there
are many directions in which to flow. For each direction in the interior of a
certain cone, the rate is an exponential, depending on the direction,
\emph{multiplied by $t^{-1/2}$} \cite{Sambarino,ChowSarkar,ELO1}. This new factor has the same origin as in
the central limit theorem: an element $\gamma$ contributes when the pair
$(d(o,\gamma o),d(o,\rho(\gamma)o))$ is near the chosen direction, and the
fluctuations across this direction are of Gaussian type, of size $\sqrt t$. When we
count tori, we integrate over all directions, the factor $t^{-1/2}$ is absorbed, and a
pure power of $a$ remains.

What if there are cusps? In the language of higher-rank dynamics, $\G_\rho$ is then no
longer an Anosov subgroup but a \emph{relatively} Anosov one. Counting tori in this setting
is an open problem, and the key dynamical input one would like to have is local mixing for
$\G_\rho$ in the presence of cusps.

\section{From circles to dynamics}

Each of our four questions can be asked in front of a picture, and each has led us to a
different kind of dynamics:
\begin{center}
\small
\begin{tabular}{@{}ll@{}}
Circle counting & geodesic flow, geodesic surfaces\\
Orbit closures & unipotent dynamics\\
Rigidity & self-joinings, higher rank\\
Torus counting & higher-rank local mixing
\end{tabular}
\end{center}
In each case the space on which the dynamics takes place has infinite volume, and tools
designed for finite volume do not apply directly. What replaces finite volume is the
geometry of the limit set: its dimension, the measure it carries, and the way it meets
circles. We began with circles in order to understand the limit set, and in the end it is
the circles that tell us how the dynamics behaves. And the simplest-looking example, which
Apollonius could have drawn, still keeps its secret.

\subsection*{Acknowledgements}
This article closely follows the text of my plenary lecture at
ICM 2026.
I thank Joy Kim, Curtis McMullen, Lori Sullivan and Yongquan Zhang for the images.
I used Claude to draw livelier versions of all figures except Figures~\ref{fig:soy},
\ref{fig:manifold}, \ref{fig:flower} and~\ref{fig:translates}, and to compute the values
tabulated in Section~3.
\begin{small}

\end{small}

\medskip\noindent
\emph{Hee Oh} is the Abraham Robinson Professor of Mathematics at Yale University. Her research focuses on homogeneous dynamics and discrete subgroups of Lie groups, with applications to geometry and number theory. 
\texttt{hee.oh@yale.edu}

\texttt{hee.oh@yale.edu}

\end{document}